\documentclass[10pt]{amsart}

\usepackage{amscd,amsmath,amssymb,euscript,tabu,multirow,float,tikz-cd,tensind,bm,mathtools,amsthm}
\tensordelimiter{?}
\usepackage[frame,cmtip,curve,arrow,matrix,line,graph]{xy}
\usepackage{xcolor,verbatim}
\usepackage[colorlinks=true, linkcolor=., citecolor=blue]{hyperref}
\usepackage{arydshln}
\usepackage{nicematrix}
\usepackage{caption}
\usepackage{enumerate}
\usepackage{stmaryrd}
\usepackage{tikz}
\usepackage{mathrsfs}
\usepackage{thmtools}
\usepackage{thm-restate}
\usepackage{todonotes}

\title{The complete Gromov--Witten partition function of $S^{6}$}
\author{Jim Bryan and Felix Thimm}

\date{\today}

\theoremstyle{plain}
\newtheorem{theorem}{Theorem}[section]

\newtheorem{corollary}[theorem]{Corollary}
\newtheorem{proposition}[theorem]{Proposition}
\newtheorem{lemma}[theorem]{Lemma}

\theoremstyle{definition}

\newtheorem{remark}[theorem]{Remark}

\theoremstyle{plain}

\theoremstyle{definition}

\newcommand{\CC}{\mathbb C}
\newcommand{\DD}{\operatorname{\mathcal{D}}}

\newcommand{\FF}{\mathcal{F}}

\newcommand{\I}{\mathcal I}
\newcommand{\J}{\mathcal J}

\newcommand{\NN}{\mathbb{N}}
\newcommand{\OO}{\mathcal O}
\newcommand{\PP}{\mathbb{P}}
\newcommand{\QQ}{\mathbb Q}

\newcommand{\RR}{\mathbb R}
\newcommand{\TT}{\mathbb T}

\newcommand{\ZZ}{\mathbb Z}
\newcommand{\ZZZ}{\mathsf{Z}}

\newcommand{\Bl}{\operatorname{Bl}}

\newcommand{\Hilb}{\operatorname{Hilb}}
\newcommand{\HilbdS}{\Hilb^{d}(S)}
\newcommand{\Hom}{\operatorname{Hom}}
\newcommand{\HHom}{\operatorname{\mathcal{H}om}}

\newcommand{\ind}{\operatorname{ind}}

\newcommand{\supp}{\operatorname{supp}}
\newcommand{\Sym}{\operatorname{Sym}}

\newcommand{\abs}[1]{\left| #1 \right|}

\newcommand{\half}{\tfrac{1}{2}}

\renewcommand{\geq}{\geqslant}

\newcommand{\alpoge}{Alp{\"o}ge}
\newcommand{\BM}{\mathsf{BM}}
\newcommand{\Cpx}{\mathsf{Cpx}_{3}}
\newcommand{\DT}{\mathsf{DT}}
\newcommand{\GW}{\mathsf{GW}}
\newcommand{\PT}{\mathsf{PT}}

\newcommand{\vir}{\mathsf{vir}}
\newcommand{\ban}{\mathsf{ban}}
\newcommand{\pt}{\mathsf{pt}}
\newcommand{\Mbar}{\overline{M}}
\newcommand{\dvec}{\mathbf{\underline{d}}}
\newcommand{\betavec}{\vec{\beta}}
\newcommand{\zerovec}{\mathbf{\underline{0}}}

\begin{document}

\begin{abstract}
Let $Y=Y(u,a_{1},a_{2})$ be the Claude--\alpoge--Engel complex
threefold which is diffeomorphic to $S^{6}$, the six-sphere. We show
that the genus $g$ Gromov--Witten invariants of $Y$ are well defined
as pairings against natural elements defined by $Y$ in the Pardon
algebra of enumeration problems. The associated genus $g$ potential
function $F_{Y}^{g}$ depends on five parameters
$q_{0},q_{1},Q_{1},Q_{2},Q_{3}$, and we provide an explicit formula
for $F_{Y}^{g}$ and the associated partition function
$Z_{Y}=\exp\left(\sum_{g=0}^{\infty}F_{Y}^{g}\lambda^{2g-2} \right)$
in terms of modular forms. Namely, we prove that
\[
Z_{Y} = \frac{\eta (q^{3}_{0})}{\eta (q_{0})^{3}}\cdot \frac{\eta
(q^{4}_{1})}{\eta (q_{1}^{2})\eta (q_{1})^{2}}\cdot 
\prod_{\dvec >\zerovec}\prod_{k\in \ZZ }
\left(1-p^{k}Q^{\dvec }
\right)^{-c(||\dvec ||,k)} 
\]
where $p=e^{i\lambda}$,
$Q^{\dvec}=Q_{1}^{d_{1}}Q_{2}^{d_{2}}Q_{3}^{d_{3}}$, $\eta (q)$ is the
Dedekind eta function, $||\dvec ||$ is a natural quadratic form, and
$c(a,k)$ are the coefficients of an explicit ratio of theta
functions. The potential functions $F^{g}_{Y}$ for $g\geq 2$ only
depend on $Q_{1},Q_{2},Q_{3}$ and (after including the constant term)
are meromorphic Siegel modular forms of genus 2 and weight $2g-2$.

This is the first complete explicit computation of the Gromov--Witten
partition function of a \emph{compact} $c_{1}=0$ threefold whose
theory is nontrivial outside genus one.
\end{abstract}

\maketitle

\section{Introduction}

In the summer of 2026, the Hopf problem was resolved: there exists a
complex manifold $Y$ which is diffeomorphic to the real six-sphere,
$Y\cong S^{6}$. A lengthy AI-generated construction of $Y$ was
produced by Claude and Levent \alpoge~  \cite{ClaudeAlpogeS6}. Philip
Engel wrote a self-contained, shorter, human account of the
construction which we will use here \cite{EngelS6}. The
Claude--\alpoge--Engel construction depends on a continuous parameter
$u$ and two discrete parameters $a_{1},a_{2}$ which we will mostly
suppress from the notation: $Y=Y(u,a_{1},a_{2})$. The threefold $Y$
admits a holomorphic map
\[
f:Y\to \PP^{1}
\]
and we let $F_{p}=f^{-1}(p)$ denote the (reduced) fiber over $p\in \PP^{1}$.

For $p\in \PP^{1}-\{0,1,\infty \}$, $F_{p}$ is a complex torus:
$F_{p}\cong \CC^{2}/\Lambda_{p}$, $\Lambda_{p}\cong \ZZ^{4}$. The
special fibers $F_{0}$ and $F_{1}$ are certain bielliptic surfaces and
they are also multiple fibers: the scheme-theoretic fibers are
$3F_{0}$ and $4F_{1}$ respectively. The special fiber $F_{\infty}$ is
a nonnormal toric surface (a banana fiber\footnote{Fibered threefolds
with banana singular fibers were called banana manifolds in
\cite{BryanBanana} and banana manifolds with very small Betti numbers
were called banana nano-manifolds in \cite{BryanPietromonacoNano}. In
that sense, $Y$ is the smallest banana nano-manifold.}, see
\cite{BryanBanana}), whose normalization is $\Bl_{3 \pt}\PP^{2}$.

We study the Gromov--Witten invariants of $Y$. Traditionally, the genus
$g$ Gromov--Witten invariants require a K\"ahler or symplectic
structure and are indexed by curve classes $\beta \in
H_{2}(Y)$. Although $Y$ is not K\"ahler and $H_{2}(Y)=0$, it still has
a rich Gromov--Witten theory. From the modern point of view, the genus
$g$ Gromov--Witten invariants can be defined for any complex threefold
(or family of threefolds) and are indexed by classes in the Pardon
Algebra of Enumeration Problems \cite{Pardon}. In particular, problems
associated to $Y$ are given by classes in $H^{0}_{c}(Z(Y))$ where
$Z(Y)$ is the Barlet space of 1-cycles on $Y$ (the complex analytic
version of the Chow variety).

It is not hard to see (Lemma~\ref{lem: curves lie in countable set of
fibers}) that a connected curve $C\subset Y$ must lie in a fiber of
$f$, and in fact it must be contained in one of a countable collection
of fibers $\{F_{p_{i}} \}_{i\in \NN}$. Then for each curve class
$\beta_{i}\in H_{2}(F_{p_{i}})$ in some fiber $F_{p_{i}}$, the
1-cycles in $Y$ supported on $F_{p_{i}}$ in the class $\beta_{i}$ form
a compact component $Z(F_{p_{i}},\beta_{i})\subset Z(Y)$ and hence
define an element $1_{Z(F_{p_{i}},\beta_{i})}\in H^{0}_{c}(Z(Y))$ in
the Pardon algebra. Let $\GW^{g}_{Y}(\beta_{i})\in \QQ$ denote the
corresponding connected genus $g$ Gromov--Witten invariant.

We will show that all the nonzero Gromov--Witten invariants are
associated to curve classes in one of the three special fibers
$F_{0},F_{1},F_{\infty}$. The effective curve classes in the banana
fiber $F_{\infty}$ are spanned by the three banana curves
$C_{1},C_{2}, C_{3}$ (the images of the boundary divisors in $\Bl_{3
\pt}\PP^{2}$ under the normalization). The bielliptic surfaces $F_{0}$
and $F_{1}$ each have Picard number 2, but we will show that all
nonzero contributions to the Gromov--Witten invariants by those
surfaces occur in the classes given by multiples of the curves
$B_{i}\subset F_{i}$ where $B_{i}$ is the reduced support of a fiber
of multiplicity 3 or 4 respectively, of the isotrivial genus 1
fibration $F_{i}\to \PP^{1}$ of the bielliptic surface.

Introducing variables $q_{i}$ and $Q_{i}$ to track the curve
classes $[B_{i}]$ and $[C_{i}] $ respectively, we find the genus $g$
Gromov--Witten potential is given by
\[
F_{Y}^{g} = \sum_{b_{0}=1}^{\infty}
\GW^{g}_{Y}\left(b_{0}[B_{0}] \right)\, q_{0}^{b_{0}}+
 \sum_{b_{1}=1}^{\infty}
\GW^{g}_{Y}(b_{1}[B_{1}])\, q_{1}^{b_{1}}+ 
\sum_{\dvec >\zerovec  
}\GW^{g}_{Y}(d_{1}[C_{1}]+d_{2}[C_{2}]+d_{3}[C_{3}])\, Q^{\dvec }
\]
where $\dvec =(d_{1},d_{2},d_{3})$,
$Q^{\dvec}=Q_{1}^{d_{1}}Q_{2}^{d_{2}}Q_{3}^{d_{3}}$, and $\dvec
>\zerovec$ means $(d_{1},d_{2},d_{3})\in \ZZ^{3}_{\geq 0}-\{(0,0,0)
\}$. The corresponding Gromov--Witten partition function is given by
\[
Z_{Y}(\lambda ,q_{0},q_{1},Q_{1},Q_{2},Q_{3}) =
\exp\left(\sum_{g=0}^{\infty}F^{g}_{Y} \lambda^{2g-2} 
\right). 
\]

Strictly speaking, $F_{Y}^{g}$ and $Z_{Y}$ defined above are the
\emph{reduced} potentials and partition function---they do not
include the constant term coming from degree-zero Gromov--Witten
invariants. These are easy to include: for $g\geq 2$ the degree-zero
Gromov--Witten invariant of $Y$ is well defined and equal to 
\begin{equation}\label{eqn: constant term Cg}
C_{g} =
\frac{B_{2g-2}|B_{2g}|}{2g(2g-2)(2g-2)!}
\end{equation}
by the computations of Maulik--Nekrasov--Okounkov--Pandharipande
\cite[\S~2.1, p.~1267]{MNOP1} and Faber--Pandharipande
\cite[Theorem~4]{FaberPandharipande}.

Our main theorem is a complete and explicit determination of $Z_{Y}$
(and hence $F^{g}_{Y}$). This is the first compact $c_{1}=0$ threefold for which
the full Gromov--Witten partition function has been explicitly
computed and is nontrivial in $g\neq 1$.\footnote{Threefolds like
$K3\times E$ have a computable but rather trivial (ordinary)
Gromov--Witten theory: all the nonzero invariants are for $g=1$ and
come from multiple covers of the curves $\pt \times E$. The
\emph{reduced} Gromov--Witten theory of $K3\times E$ is of course much
richer \cite{OberdieckPandharipande,OberdieckPixton}. }

\begin{theorem}\label{thm: main theorem}
The Gromov--Witten partition function of $Y$ is given by
\begin{equation}\label{eqn: main formula for Z}
Z_{Y}  =  \frac{\eta (q^{3}_{0})}{\eta (q_{0})^{3}}\cdot \frac{\eta
(q^{4}_{1})}{\eta (q_{1}^{2})\eta (q_{1})^{2}}\cdot  \prod_{\dvec > \zerovec }\;  \prod_{k\in \ZZ}
\left(1-p^{k}Q^{\dvec }\right)^{-c(||\dvec ||,k)}
\end{equation}
where $p=e^{i\lambda}$, 
\[
\eta (q) = q^{\tfrac{1}{24}}\prod_{n=1}^{\infty}(1-q^{n})
\]
is the Dedekind eta function, $||\dvec || =
2d_{1}d_{2}+2d_{2}d_{3}+2d_{3}d_{1}-d_{1}^{2}-d_{2}^{2}-d_{3}^{2}$, 
and where the
$c(||\dvec ||,k)$ are the integers given by
\[
\sum_{a=-1}^{\infty} \,\,\sum_{k\in \ZZ} c(a,k) Q^{a}
y^{k} = \frac{\sum_{k\in \ZZ}
Q^{k^{2}}(-y)^{k}}{\left(\sum_{k\in \ZZ +\half} Q^{2k^{2}}(-y)^{k}
\right)^{2}} \quad .
\]
\end{theorem}

\begin{remark}\label{rem: Fgs from Zg and Siegel forms}
The fixed $g$ reduced Gromov--Witten potentials $F^{g}_{Y}$ are obtained from
$Z_{Y}$ by taking the logarithm of $Z_{Y}$ and expanding in $\lambda$. We may write the log of the product as a
sum of the log of the three factors:
\[
F^{g}_{Y} = F_{0}^{g}(q_{0}) + F_{1}^{g}(q_{1}) + F_{\infty
}^{g}(Q_{1},Q_{2},Q_{3})
\]
and these correspond to the local contributions of the three special
fibers $F_{0}$, $F_{1}$, and $F_{\infty}$. The full Gromov--Witten
potential for $g\geq 2$ is
\[
F_{Y,\mathsf{full}}^{g} = F_{Y}^{g}+C_{g}
\]
where $C_{g}$ is given in Equation~\eqref{eqn: constant term Cg}. The
functions $F^{g}_{\infty}+C_{g}$ were determined by Pietromonaco in
\cite[Appendix A]{BryanBanana} to be the Maass lifts of explicit weak
Jacobi forms of weight $2g-2$ and index 1; for $g\geq 2$ they are
meromorphic Siegel modular forms of genus 2 and weight
$2g-2$. Clearly, $F_{0}^{g}=F_{1}^{g}=0$ if $g\neq 1$. The genus 1
contributions $F^{1}_{0}$ and $F^{1}_{1}$ also have modular
interpretations. Namely, $\exp\left(F^{1}_{0}(q_{0}) \right)=\eta
(q_{0}^{3})\eta (q_{0})^{-3}$ and $\exp\left(F^{1}_{1}(q_{1})
\right)=\eta (q_{1}^{4})\eta (q_{1}^{2})^{-1}\eta (q_{1})^{-2}$ are
weakly holomorphic modular forms of weight $-1$ for the congruence
subgroups $\Gamma_{0}(3)$ and $\Gamma_{0}(4)$ respectively.
\end{remark}

\begin{remark}
The proof of our main theorem will be by computing the
Pandharipande--Thomas (PT) partition function of $Y$. By the GW/PT
correspondence, proved by Pardon \cite{Pardon}, this is the same as
the Gromov--Witten (GW) partition function up to the change of
variables $p=e^{i\lambda}$ present in the theorem. It is
straightforward to reduce the partition function to the contribution
coming from local neighborhoods of the special fibers $F_{0}$,
$F_{1}$, and $F_{\infty}$. The contribution of the local banana fiber
$F_{\infty}$ is essentially the same as the computation done in
\cite{BryanBanana} using localization and the topological vertex. The
contribution from the local bielliptic surfaces $F_{0}$ and $F_{1}$ is
new and utilizes a global description of the relevant moduli spaces
of $\CC^{\times}$-fixed stable pairs as the zero locus of a vector field on a smooth space.
\end{remark}

\subsection{AI disclosure} ChatGPT was used as an assistant in the
course of the research for this paper, but the paper itself was
written entirely by the authors, who have checked and fully understand
all mathematical arguments and take full responsibility for its
contents. In particular, GPT found the global description of the
moduli spaces of $\CC^{\times}$-fixed stable pairs on the local
bielliptic fibers. GPT was also used to provide referee-style feedback
on drafts of the paper and to assist with editing.

\section{The enumerative geometry of $Y$ and the reduction to local
invariants}\label{sec: enumerative geometry of Y}

\subsection{The Pardon Theory of $Y$} We will use the language of
Pardon theory for describing the enumerative geometry of $Y$. Pardon's
theory isn't strictly necessary for making sense of the enumerative
geometry of $Y$; as we will see below, the invariants all reduce to
the local invariants of the fibers which can be defined using the
usual framework of fixing a genus and a curve class. However Pardon's
theory provides the most general way to talk about curve counting on
threefolds and it provides a convenient language for the discussion
here.

Pardon's theory gives a broad framework for discussing the enumerative
geometry of complex threefolds including cases where the threefold is
not algebraic, or K\"ahler, or even compact. The basic objects in
Pardon's theory are a pair of bialgebras which are universal
receptacles for curve counting on threefolds: the Pardon algebra of
enumerative theories and the dual Pardon algebra of enumerative
problems \cite{Pardon}. Let $Z(Y)$ be the Barlet space of holomorphic
1-cycles on $Y$ (the analytic version of the Chow variety). This is a
complex analytic space, not of finite type (it has an infinite number
of connected components). Then an element
\[
\alpha \in H^{0}_{c}(Z(Y))
\]
determines a class in $H^{*}_{c}(\ZZZ /\Cpx )$, the Pardon algebra of
enumerative problems. These classes may be paired against classes in
the dual algebra $H_{*}^{\BM }(\ZZZ /\Cpx )$, the Pardon algebra of
enumerative theories (see \cite[Definition~3.1]{Pardon} for definitions of
$H_{c}^{*}(\ZZZ /\Cpx )$ and $H_{*}^{\BM }(\ZZZ /\Cpx )$ and note that
Pardon uses $H_{*}^{rel\infty}$ instead of $H_{*}^{\BM}$ for
Borel--Moore homology). The enumerative theories we are interested in
are
\[
[\PT_{n}],[\GW_{g}]\in H^{\BM }_{*}(\ZZZ /\Cpx ),
\]
namely ``Euler number $n$ Pandharipande--Thomas theory'' and ``genus
$g$ (possibly disconnected) Gromov--Witten theory''.  The numerical
invariants are given by the dual pairings $\left\langle \alpha
,[\PT_{n}] \right\rangle$ and $\left\langle \alpha , [\GW_{g}]
\right\rangle$ and can be described concretely as follows.

Let $\Mbar_{g}^{\bullet}(Y)$ and $\PT_{n}(Y)$ be the moduli spaces of
(possibly disconnected\footnote{The bullet here is to convey that the
domain curve may be disconnected and we define the genus of a
disconnected curve to be the sum of the arithmetic genera of the
components of the curve plus 1 minus the number of connected
components. We disallow a connected component to map to a point. })
genus $g$ stable maps to $Y$ and Euler number $n$ stable pairs on $Y$
respectively. We note that unlike the usual notation where one fixes a
curve class, here we consider all maps/pairs with a fixed genus/Euler
number. The spaces are noncompact and not of finite
type. Nevertheless, they admit virtual fundamental classes which are
Borel--Moore cycles. Since $c_{1}(Y)=0$, the virtual classes are of
dimension zero.
\begin{align*}
[\Mbar^{\bullet}_{g}(Y)]^{\vir}&\in H_{0}^{\BM}(\Mbar^{\bullet}_{g}(Y))\\
[\PT_{n}(Y)]^{\vir} &\in  H_{0}^{\BM}(\PT_{n}(Y))
\end{align*}

These moduli spaces admit \emph{proper} maps to the space of 1-cycles
\begin{align*}
\pi^{\GW}:& \Mbar^{\bullet}_{g}(Y) \to Z(Y)\\
\pi^{\PT}:& \PT_{n}(Y) \to Z(Y)
\end{align*}
and consequently, we may take proper pushforward of the virtual
classes to get classes in $H_{0}^{\BM}(Z(Y))$. The pairings in the
Pardon algebra can then be given concretely as
\[
\left\langle \alpha ,[\GW_{g}] \right\rangle =
\int_{\pi^{\GW}_{*}[\Mbar^{\bullet}_{g}(Y)]^{\vir}}\alpha \quad ,\quad  \quad 
\left\langle \alpha ,[\PT_{n}] \right\rangle =
\int_{\pi^{\PT}_{*}[\PT_{n}(Y)]^{\vir}}\alpha .
\]

Summing these into generating functions we define
\[
\ZZZ^{\PT}_{Y}(\alpha ) = \sum_{n\in \ZZ} \left\langle \alpha
,[\PT_{n}] \right\rangle (-p)^{n} 
\]
and
\[
\ZZZ^{\GW}_{Y}(\alpha ) = \sum_{g\in \ZZ} \left\langle \alpha
,[\GW_{g}] \right\rangle \lambda ^{2g-2}.  
\]
Pardon proves that 
\[
\ZZZ^{\GW}_{Y}(\alpha ) = \ZZZ^{\PT}_{Y}(\alpha )
\]
after making the substitution $p=e^{i\lambda}$.

We next wish to determine the possible enumerative problems $\alpha\in
H_{c}^{0}(Z(Y))$.

\begin{lemma}\label{lem: curves lie in countable set of fibers}
If $C\subset Y$ is a connected holomorphic (reduced) curve, then
$C\subset F_{p_{i}}$ where $F_{p_{i}}$ is one of a countable number of
fibers $\{F_{p_{i}} \}_{i\in \NN}$, $p_{i}\in \PP^{1}$. 
\end{lemma}
\begin{proof}
$C$ must intersect nontrivially with some fiber $F_{p}$, that is
$F_{p}\cap C\neq \emptyset$. But since $Y$ is topologically a
6-sphere, the classes $[C]\in H_{2}(Y)$ and $[F_{p}]\in H_{4}(Y)$ are
necessarily zero and hence
\[
[C]\cdot [F_{p}] = 0.
\]
But then since $C\cap F_{p}\neq \emptyset$, we must have $C\subset
F_{p}$.

By \cite[Corollary 9.8]{ClaudeAlpogeS6}, the very general fiber of
$Y\to \PP^{1}$ has algebraic dimension zero and consequently has no
holomorphic curves. The Lemma then follows.
\end{proof}

Lemma~\ref{lem: curves lie in countable set of fibers} allows us to
have the following description of the space of 1-cycles on $Y$.
\begin{lemma}\label{lem: structure of Z(Y)}
Let $\beta_{i}\in H_{2}(F_{p_{i}})$ be a curve class and let
$Z_{\beta_{i}}(F_{p_{i}})$ be the space of 1-cycles on $F_{p_{i}}$ in
the class $\beta_{i}$. Note that $Z_{\beta_{i}}(F_{p_{i}})$ is compact
and if $\beta_{i}=0$ then $Z_{0}(F_{p_{i}})=\pt$ corresponding to the
empty 1-cycle. Then
\[
Z(Y) = \bigsqcup_{\betavec }
\; \prod_{i\geq 1} Z_{\beta_{i}}(F_{p_{i}}) 
\]
where the disjoint union is over all sequences $\betavec  =
(\beta_{1},\beta_{2},\dotsc )$ where all but finitely many $\beta_{i}$
are zero. 
\end{lemma}
\begin{proof}
This follows directly from Lemma~\ref{lem: curves lie in countable set
of fibers} since any 1-cycle on $Y$ then must be a finite union of
cycles supported on some finite set of the fibers $\{F_{p_{i}}
\}_{i\in \NN}$. Let $\sigma$ be the continuous map from $Z(Y)$ to
finite subsets of $\{p_{1},p_{2},\dotsc \}$.  Then since the Barlet
space is locally connected, for any finite subset $S$, the preimage
$\sigma^{-1}(S)$ must be open and closed in the topology of $Z(Y)$
(despite the countable set $\{p_{1},p_{2}, \dotsc \}\subset \PP^{1}$
being dense). Thus each displayed product is open and closed in
$Z(Y)$.
\end{proof}

Let $1_{\betavec}\in H^{0}_{c}(Z(Y))$ be the characteristic function
of the compact component $\prod_{i}Z_{\beta_{i}}(F_{p_{i}})$. Then we
have the corresponding numerical PT invariants:
\[
\left\langle 1_{\betavec},[\PT_{n}] \right\rangle =
\int_{\pi^{\PT}_{*}[\PT_{n}(Y)]^{\vir}} 1_{\betavec}
\]
and the corresponding generating series
\[
\ZZZ_{Y}^{\PT}(1_{\betavec} ) = \sum_{n\in \ZZ} \left\langle
1_{\betavec},[\PT_{n}] \right\rangle\; (-p)^{n}. 
\]

\begin{lemma}\label{lem: Z(betavec) is product of local series}
Let $\beta_{i_{1}},\dotsc ,\beta_{i_{N}}$ be the nonzero entries of
$\betavec$. We will abuse notation and also write $\beta_{i_{k}}$ for
the vector whose only nonzero entry is $\beta_{i_{k}}$. Then
\[
\ZZZ^{\PT}_{Y}(1_{\betavec} ) =
\prod_{k=1}^{N}\ZZZ^{\PT}_{Y}(1_{\beta_{i_{k}}}) 
\]
\end{lemma}
\begin{proof}
The invariants $\left\langle 1_{\betavec},[\PT_{n}]
\right\rangle$ only involve the components of the stable pairs moduli
space which map to
$\prod_{k=1}^{N}Z_{\beta_{i_{k}}}(F_{p_{i_{k}}})$. Let
$\PT_{n}(Y,\betavec )$ be the moduli space of stable pairs $
\left\{\OO_{Y}\to \FF \right\}$ where $\FF$ is
set-theoretically supported on $F_{p_{i_{1}}}\cup \dotsb \cup
F_{p_{i_{N}}}$, $\chi (\FF)=n$, and $[\supp
(\FF)|_{p_{i_{k}}}]=\beta_{i_{k}}$. Then
\[
\left\langle 1_{\betavec},[\PT_{n}] \right\rangle =
\int_{\pi^{\PT}_{*}[\PT_{n}(Y)]^{\vir}} 1_{\betavec} =
\int_{[\PT_{n}(Y,\betavec)]^{\vir}} 1.
\]
Let $\Delta_{1},\dotsc, \Delta _{N}$ be disjoint analytic open disks
about $p_{i_{1}},\dotsc ,p_{i_{N}}\in \PP^{1}$ and let
$Y_{\Delta_{k}}=f^{-1}(\Delta_{k})$. Since the support of the stable
pairs in the moduli space $\PT_{n}(Y,\betavec )$ lies
set-theoretically in $F_{p_{i_{1}}}\cup \dotsb \cup F_{p_{i_{N}}}$, we
may replace $Y$ with $Y_{\Delta_{1}}\cup \dotsb \cup Y_{\Delta_{N}}$
and obtain an isomorphism
\[
\PT_{n}(Y,\betavec ) \cong  \PT_{n}(Y_{\Delta_{1}}\cup
\dotsb\cup  Y_{\Delta_{N}},\betavec ). 
\]

The Pardon algebra of enumeration problems has a product structure
induced from disjoint union of threefolds and he shows that the
generating series $\ZZZ^{\PT}_{Y}(\alpha )$ are multiplicative with
respect to that product structure \cite[\S~3.5]{Pardon}. Combining with
the isomorphism of moduli spaces above we get:
\[
\ZZZ^{\PT}_{Y}(1_{\betavec}) = \ZZZ^{\PT}_{Y_{\Delta_{1}}\cup \dotsb
\cup Y_{\Delta_{N}}}(1_{\betavec})=
\prod_{k=1}^{N}\ZZZ^{\PT}_{Y_{\Delta_{k}}}(1_{\beta_{i_{k}}}) 
\]
which then implies the Lemma. 
\end{proof}

\subsection{Vanishing.}\label{subsec: vanishing}

Lemma~\ref{lem: Z(betavec) is product of local series} says that to
compute the invariants, it suffices to compute the ``local''
invariants of a fiber, namely $\ZZZ^{\PT}_{Y}(1_{\beta_{i}})$, which
recall is the generating series of the PT invariants associated to pairs
with reduced support in $F_{p_{i}}$ of class $\beta_{i}\in
H_{2}(F_{p_{i}})$. The following proposition says that we only need
consider the local invariants of the three special fibers.

\begin{proposition}\label{prop: Z(beta_i) is trivial if p_i isa smooth
fiber} Suppose that $p_{i}\in \PP^{1}-\{0,1,\infty \}$. Then
$\ZZZ^{\PT}_{Y}(1_{\beta_{i}})=0$ for all nonzero $\beta_{i}\in H_{2}(F_{p_{i}})$.
\end{proposition}
\begin{proof}
Let $\Delta$ be an open analytic disk in $\PP^{1}-\{0,1,\infty \}$
about $p_{i}$. Since the PT invariants in the generating series
$\ZZZ^{\PT}_{Y}(1_{\beta_{i}})$ only use stable pairs
set-theoretically supported on $F_{p_{i}}$, we may replace $Y$ with
the tubular neighborhood $Y_{\Delta}=f^{-1}(\Delta )$ :
\[
\ZZZ^{\PT}_{Y}(1_{\beta_{i}})=\ZZZ^{\PT}_{Y_{\Delta
}}(1_{\beta_{i}}). 
\]

Engel shows that for $p\notin \{0,1,\infty \}$, $F_{p}$ is a
non-necessarily algebraic complex torus, namely $F_{p}\cong
\CC^{2}/\Lambda_{p}$ where $\Lambda_{p}\cong \ZZ^{4}$.  Indeed, he
shows that
\[
Y-\{F_{0},F_{1},F_{\infty} \} \to \PP^{1}-\{0,1,\infty \}
\]
is a fibration by complex tori, and so $Y_{\Delta}\to \Delta$ is a
fibration by complex tori. Then, after possibly further shrinking
$\Delta$, we may assume
that $Y_{\Delta}$ is given by
\[
Y_{\Delta} = (\CC^{\times}\times\CC^{\times}\times \Delta)/\ZZ^{2}
\]
with a $\ZZ^{2}$-action that is generated by 
\[
(w,z,s)\mapsto (a(s)w,b(s)z,s), \quad (w,z,s)\mapsto (c(s)w,d(s)z,s)
\]
where $a(s),b(s),c(s),d(s)$ are nonvanishing holomorphic functions.
The natural $(\CC^{\times})^{2}$-action on the first two factors then
descends to a holomorphic (non-algebraic) action on the quotient
$Y_{\Delta }$, which acts transitively on the fibers.

The threefold $Y_{\Delta}$ has a trivial canonical bundle and so by a
theorem of Behrend \cite{Behrend} 
\[
\int_{[\PT_{n}(Y_{\Delta },\beta_{i})]^{\vir}} 1 = e(\PT_{n}(Y_{\Delta },\beta_{i}),\nu )
\]
where $\nu :\PT_{n}(Y_{\Delta },\beta_{i}) \to \ZZ$ is Behrend's constructible
function and 
\[
e(\PT_{n}(Y_{\Delta },\beta_{i} ),\nu ) = \sum_{k\in \ZZ}k\cdot e(\nu^{-1}(k))
\]
is the Behrend function--weighted Euler characteristic. To prove the
proposition, we wish to show the above weighted Euler characteristic
is zero. To do this, we note that the $(\CC^{\times})^{2}$-action on
$Y_{\Delta}$ induces an action on $\PT_{n}(Y_{\Delta},\beta_{i} )$
which we claim is fixed-point-free. Indeed, if $\{\OO \to \FF
\}$ were a stable pair that was fixed by the action of
$\CC^{\times}\times \CC^{\times}$, then its support in $F_{p_{i}}$
would also be fixed. But its support is an effective curve which
cannot be fixed by a transitive action on $F_{p_{i}}$.

Since  $\PT_{n}(Y_{\Delta},\beta_{i} )$ has a fixed-point-free action
by $\CC^{\times}\times \CC^{\times}$, and the Behrend function is
invariant under automorphisms, the Behrend function--weighted
Euler characteristic is necessarily zero and the proposition is proved.
\end{proof}

\subsection{The overall shape of the partition function}

From the vanishing of the previous section, we see that the only
$\betavec$ with nontrivial PT invariants are $\betavec =
(\beta_{0},\beta_{1},\beta_{\infty})$ where
\[
\beta_{0}\in H_{2}(F_{0}),\quad \beta_{1}\in H_{2}(F_{1}),\quad
\beta_{\infty }\in H_{2}(F_{\infty }). 
\]

The cone of effective curve classes in $F_{\infty}$ is generated by
the classes of the banana curves $C_{1},C_{2},C_{3}\subset
F_{\infty}$.  The cones of effective curve classes in $F_{0}$ and
$F_{1}$ are generated by the classes of curves $B_{i},D_{i}\subset
F_{i}$ where $B_{i}$ is a primitive fiber of the natural map $F_{i}\to
\PP^{1}$ and $D_{i}$ is a general fiber of the Albanese
map\footnote{Generation in the case of $F_{0}$ and $F_{1}$ is over
$\QQ$. Integral generators are given by the classes $B_{i}$ and
$\tfrac{1}{c_{i}}D_{i}$ where $c_{0}=3$ and $c_{1}=2$. See
\cite[Theorem~1.4 and Remark~1.6]{Serrano} for details.}.

We assign variables 
\[
(q_{0},s_{0}),(q_{1},s_{1}),(Q_{1},Q_{2},Q_{3})
\]
to track the classes 
\[
(B_{0},D_{0}),(B_{1},D_{1}),(C_{1},C_{2},C_{3})
\]
and thus can define the complete PT partition function:

\[
\ZZZ^{\PT}_{Y}(p,q_{0},s_{0},q_{1},s_{1},Q_{1},Q_{2},Q_{3}) =
\sum_{d_{1},d_{2},d_{3}} \; \sum_{b_{0},a_{0}}\;   \sum_{b_{1},a_{1}}
\; \ZZZ^{\PT}_{Y}(1_{\betavec }) \; q_{0}^{b_{0}}s_{0}^{a_{0}} q_{1}^{b_{1}}s_{1}^{a_{1}}
Q_{1}^{d_{1}} Q_{2}^{d_{2}} Q_{3}^{d_{3}} 
\]
where $\betavec =(\beta_{0},\beta_{1},\beta_{\infty})$ with 
\[
\beta_{0}=b_{0}B_{0}+a_{0}D_{0},\quad \beta_{1}
=b_{1}B_{1}+a_{1}D_{1}, \quad \beta_{\infty} =
d_{1}C_{1}+d_{2}C_{2}+d_{3}C_{3}.
\]

We let $Y_{0}$, $Y_{1}$, $Y_{\infty}$ be tubular neighborhoods of the
special fibers $F_{0}$, $F_{1}$, and $F_{\infty}$. That is, we let
$Y_{i}=f^{-1}(\Delta)$ where $\Delta$ is an analytic open disk about
the point $i\in \{0,1,\infty \}$. Then the full partition function is
a product of local partition functions:
\begin{equation}\label{eqn: ZPT=ZY0*ZY1*ZYinfty}
\ZZZ^{\PT}_{Y}(p,q_{0},s_{0},q_{1},s_{1},Q_{1},Q_{2},Q_{3}) =
\ZZZ^{\PT}_{Y_{0}}(p,q_{0},s_{0})\cdot
\ZZZ^{\PT}_{Y_{1}}(p,q_{1},s_{1})\cdot  \ZZZ^{\PT}_{Y_{\infty
}}(p,Q_{1},Q_{2},Q_{3}). 
\end{equation}

We see the main task is to compute the local PT partition functions
$\ZZZ^{\PT}_{Y_{0}}$, $\ZZZ^{\PT}_{Y_{1}}$, and $\ZZZ^{\PT}_{Y_{\infty
}}$ which will be done in the next two sections.

\section{Local invariants of the banana fiber}\label{sec: local invs of banana fiber}

The goal of this section is to compute the local partition function
$\ZZZ^{\PT}_{Y_{\infty}}(p,Q_{1},Q_{2},Q_{3})$. This is done by
comparing $Y_{\infty }$, the tubular neighborhood of the banana fiber
$F_{\infty}$ in the Engel threefold to $Y_{\ban}$, the tubular
neighborhood of a banana fiber in the standard banana manifold. We
show that the PT partition functions of $Y_{\infty}$ and $Y_{\ban}$
agree and we use the computation of the latter case which was done in
\cite{BryanBanana}.

Recall that the Engel banana neighborhood $Y_{\infty}$ is given by 
\[
Y_{\infty} = f^{-1}(\Delta )
\]
where $\Delta \subset \PP^{1}$ is an open analytic disk about the
point $\infty \in \PP^{1}$. Let $q$ be the coordinate on $\Delta$, let
$\Delta^{\circ}=\Delta -\{0 \}$, and let 
\[
Y^{\circ}_{\infty} = f^{-1}(\Delta^{\circ}).
\]

Then by \cite[Proposition~2.7]{EngelS6}
\[
Y^{\circ}_{\infty}\cong \left(\CC^{\times}\times \CC^{\times}\times \Delta^{\circ} \right)/\ZZ^{2}
\]
where the generators of the $\ZZ^{2}$-action are given by
\[
(z,w)\mapsto (c_{1}qz,c_{2}w),\quad (z,w)\mapsto (c_{3}z,c_{4}qw)
\]
where $c_{i}\in \CC^{\times}+O(q)$ are certain holomorphic units on
$\Delta$. Note that $Y^{\circ}_{\infty}$ has a holomorphic
$(\CC^{\times})^{2}$-action covering the identity on $\Delta^{\circ}$
given by the scaling action $(z,w)\mapsto (\lambda z,\mu w)$. By
\cite[Proposition~2.8]{EngelS6}, this action extends to $Y_{\infty}$
and acts torically on the central fiber $F_{\infty}$.

Let $S\to \PP^{1}$ be a rational elliptic surface with 12 $I_{1}$
singular fibers. Then the \emph{standard banana manifold} is
(cf. \cite{BryanBanana}) given by
\[
X_{\ban} = \Bl_{D}(S\times_{\PP^{1}} S),
\]
the blowup of the Weil divisor $D\subset S\times_{\PP^{1}}S$ given by
the diagonal. Let 
\[
Y_{\ban} \to \Delta 
\]
be a tubular neighborhood of a singular fiber of $X_{\ban}\to
\PP^{1}$, namely the preimage of a holomorphic disk $\Delta \subset
\PP^{1}$ centered at a point in $\PP^{1}$ corresponding to a singular
fiber of $S\to \PP^1$.

We call $Y_{\ban }$ the \emph{standard banana neighborhood}. It is a
special case of the Engel construction referred to above, namely when
the holomorphic units $c_{1},c_{2},c_{3},c_{4}$ are all identically
1. The central fiber of both $Y_{\ban}$ and $Y_{\infty}$ is
\[
F_{\infty} = \Bl_{3 \pt} \PP^{2} / C_{i}\sim C_{i}',
\]
the nonnormal toric surface obtained by gluing the boundary divisors
in normal crossings. Here $C_{1},C_{2},C_{3},C_{1}',C_{2}',C_{3}'$ are
the boundary divisors of $\Bl_{3 \pt}\PP^{2}$ arranged in their cyclic
order. The three curves $C_{1},C_{2},C_{3}\subset F_{\infty}$ are the
banana curves: they are all isomorphic to $\PP^{1}$, have normal
bundle $\OO (-1)\oplus \OO (-1)$, and meet each other pairwise in 2
points $p,q$.

\begin{figure}[H]
\centering
% Three-panel banana-fiber diagram. Requires TikZ and the manuscript's
% \Bl, \pt and \PP macros.
% Insert inside a figure environment, with \centering.
% The three scopes below can be edited independently.
% Panel A: the skew hexagon of Bryan, Figure 4, with opposite sides paired.
% Panel B: the left-hand picture of Bryan, Figure 2 (original paths).
% Panel C: the right-hand picture of Bryan, Figure 2, with partition labels.
\begingroup
\begin{tikzpicture}[
  scale=0.78,
  font=\small,
  line width=0.45pt,
  line cap=round,
  line join=round,
  hex vertex/.style={circle,draw=black,line width=0.35pt,
    inner sep=0pt,minimum size=3.8pt}
]

% PANEL A: normalization and its boundary identifications.
% Counterclockwise from the lower-left corner, the vertices are q,p,q,p,q,p
% and the sides are C_1,C_2,C_3,C_1',C_2',C_3'.
\begin{scope}
  \coordinate (hexA) at (-2,-2);
  \coordinate (hexB) at (0,-2);
  \coordinate (hexC) at (2,0);
  \coordinate (hexD) at (2,2);
  \coordinate (hexE) at (0,2);
  \coordinate (hexF) at (-2,0);

  \fill[blue!6] (hexA)--(hexB)--(hexC)--(hexD)--(hexE)--(hexF)--cycle;
  \draw (hexA)--(hexB)--(hexC)--(hexD)--(hexE)--(hexF)--cycle;
  \node[font=\large] at (0,0) {$\Bl_{3\pt}\PP^2$};

  % Opposite sides carry the same gluing mark: the count equals the subscript.
  % C_1 and C_1': one mark.
  \draw (-1,-2.13)--(-1,-1.87);
  \draw (1,1.87)--(1,2.13);
  % C_2 and C_2': two marks.
  \begin{scope}[shift={(1,-1)},rotate=45]
    \foreach \t in {-0.065,0.065}
      \draw (\t,-0.13)--(\t,0.13);
  \end{scope}
  \begin{scope}[shift={(-1,1)},rotate=45]
    \foreach \t in {-0.065,0.065}
      \draw (\t,-0.13)--(\t,0.13);
  \end{scope}
  % C_3 and C_3': three marks.
  \foreach \t in {-0.12,0,0.12} {
    \draw (1.87,{1+\t})--(2.13,{1+\t});
    \draw (-2.13,{-1+\t})--(-1.87,{-1+\t});
  }

  \node[below=6pt]       at (-1,-2) {$C_1$};
  \node[below right=5pt] at (1,-1)  {$C_2$};
  \node[right=6pt]       at (2,1)   {$C_3$};
  \node[above=6pt]       at (1,2)   {$C_1'$};
  \node[above left=5pt]  at (-1,1)  {$C_2'$};
  \node[left=6pt]        at (-2,-1) {$C_3'$};

  \node[hex vertex,fill=white]    at (hexA) {};
  \node[hex vertex,fill=gray!55]  at (hexB) {};
  \node[hex vertex,fill=white]    at (hexC) {};
  \node[hex vertex,fill=gray!55]  at (hexD) {};
  \node[hex vertex,fill=white]    at (hexE) {};
  \node[hex vertex,fill=gray!55]  at (hexF) {};

  \node[below left=2pt]  at (hexA) {$q$};
  \node[below right=2pt] at (hexB) {$p$};
  \node[below right=2pt] at (hexC) {$q$};
  \node[above right=2pt] at (hexD) {$p$};
  \node[above left=2pt]  at (hexE) {$q$};
  \node[above left=2pt]  at (hexF) {$p$};
\end{scope}

% PANEL B: the three rational curves, copied from configuration.tex.
\begin{scope}[xshift=6.1cm]
  \draw (0,0) ellipse (2.4 and 2);
  \draw (0,0) ellipse (0.6cm and 2cm);
  \draw (0,0) ellipse (1.2cm and 2cm);
  \draw (-0.6,0) arc (180:360:0.6 and 0.3);
  \draw[dashed] (-0.6,0) arc (180:0:0.6cm and 0.3cm);
  \draw (1.2,0) arc (180:360:0.6cm and 0.3cm);
  \draw[dashed] (1.2,0) arc (180:0:0.6cm and 0.3cm);
  \draw (-2.4,0) arc (180:360:0.6cm and 0.3cm);
  \draw[dashed] (-2.4,0) arc (180:0:0.6cm and 0.3cm);

  \node[below] at (0,-2) {$p$};
  \node[above] at (0,2)  {$q$};
  \node at (0,0.6)      {$C_2$};
  \node at (-1.8,0.6)   {$C_1$};
  \node at (1.8,0.6)    {$C_3$};
\end{scope}

% PANEL C: the two trivalent vertices and the paired external legs.
% This panel is slightly larger than in the first version.
% Unprimed profiles are at p=(-0.8,-0.8); primed profiles at q=(0.8,0.8).
% Horizontal C_1 legs: lambda/lambda'.
% Diagonal C_2 edge: mu/mu'.  Vertical C_3 legs: nu/nu'.
\begin{scope}[xshift=11.85cm]
  \draw (-2.3,-0.8)--(-0.8,-0.8)--(0.8,0.8)--(2.3,0.8);
  \draw (-0.8,-2.3)--(-0.8,-0.8)--(0.8,0.8)--(0.8,2.3);

  % Gluing marks agree with Panel A: one on C_1, three on C_3.
  \draw (-1.95,-0.93)--(-1.95,-0.67);
  \draw (1.95,0.67)--(1.95,0.93);
  \foreach \t in {-0.12,0,0.12} {
    \draw (-0.93,{-1.95+\t})--(-0.67,{-1.95+\t});
    \draw (0.67,{1.95+\t})--(0.93,{1.95+\t});
  }

  % Curve names: C_1 and C_3 sit farther along their external legs.
  \node[below=3pt,inner sep=1pt]       at (-1.95,-0.8) {$C_1$};
  \node[below right=0pt,inner sep=1pt] at (0,0) {$C_2$};
  \node[left=3pt,inner sep=1pt]        at (0.8,2.05) {$C_3$};

  % Each partition label is placed on its own outgoing half-edge.
  % Lower-left vertex: west=lambda, northeast=mu, south=nu.
  \path (-0.8,-0.8)--(-2.3,-0.8)
    node[pos=0.30,above=1pt,inner sep=1pt] {$\lambda$};
  \path (-0.8,-0.8)--(0.8,0.8)
    node[pos=0.25,above left=0pt,inner sep=1pt] {$\mu$};
  \path (-0.8,-0.8)--(-0.8,-2.3)
    node[pos=0.30,right=1pt,inner sep=1pt] {$\nu$};

  % Upper-right vertex: east=lambda', southwest=mu', north=nu'.
  \path (0.8,0.8)--(2.3,0.8)
    node[pos=0.30,below=1pt,inner sep=1pt] {$\lambda'$};
  \path (0.8,0.8)--(-0.8,-0.8)
    node[pos=0.25,above left=0pt,inner sep=1pt] {$\mu'$};
  \path (0.8,0.8)--(0.8,2.3)
    node[pos=0.30,left=1pt,inner sep=1pt] {$\nu'$};
\end{scope}

\end{tikzpicture}
\endgroup
\caption{The ``momentum polytope'' of $F_{\infty}$, the banana
configuration of curves, and the topological vertex diagram.}
\label{fig:banana-diagram}
\end{figure}
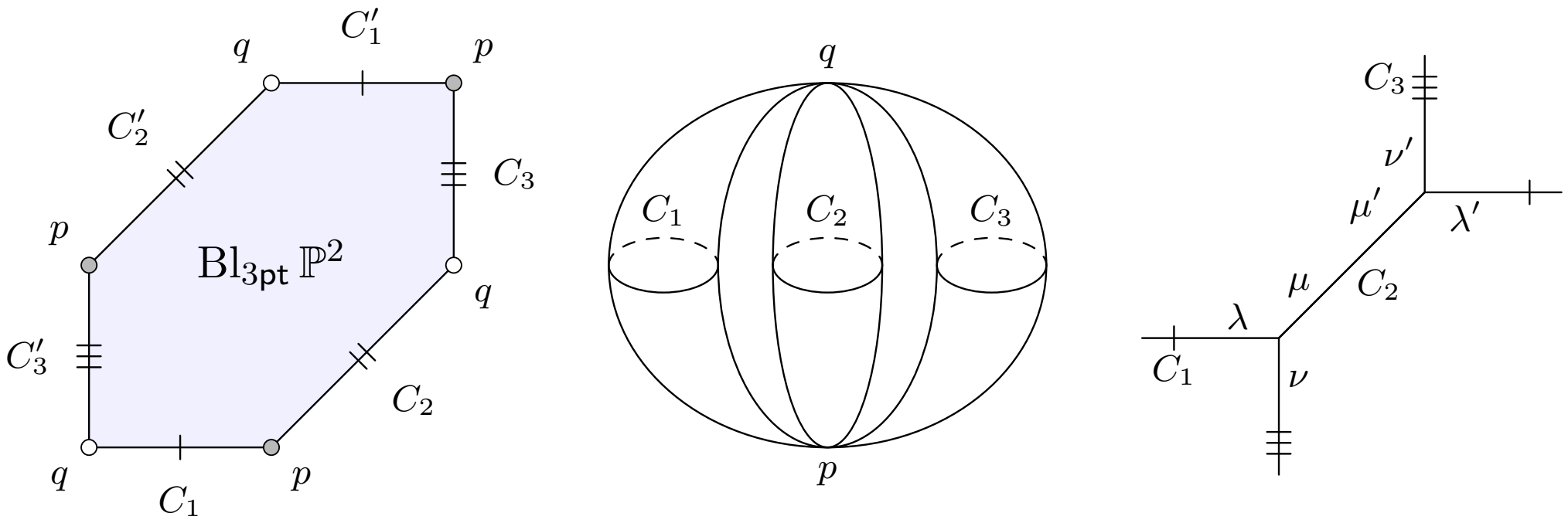

The partition functions $\ZZZ^{\PT}_{Y_{\ban}}$ and
$\ZZZ^{\PT}_{Y_{\infty }}$  may be computed by $(\CC^{\times})^{2}$
virtual localization. The main claim of this section is
\begin{proposition}\label{prop: ZYinfty=ZYban}
Let $\ZZZ^{\PT}_{Y_{\infty}}(p,Q_{1},Q_{2},Q_{3})$ be the partition
function of $Y_{\infty}$ as in Equation~\eqref{eqn:
ZPT=ZY0*ZY1*ZYinfty}. Let $\ZZZ^{\PT}_{Y_{\ban}}(p,Q_{1},Q_{2},Q_{3})$
be the corresponding partition function of the standard banana
neighborhood. Then
\[
\ZZZ^{\PT}_{Y_{\infty}} = \ZZZ^{\PT}_{Y_{\ban}}. 
\]
\end{proposition}

\begin{corollary}\label{cor: formula for ZYinfty}
The partition function of $Y_{\infty}$ is given by
\[
\ZZZ^{\PT}_{Y_{\infty}}(p,Q_{1},Q_{2},Q_{3}) = \prod_{\dvec >\zerovec}\prod_{k\in \ZZ }
\left(1-p^{k}Q^{\dvec }
\right)^{-c(||\dvec ||,k)} 
\]
where $||\dvec ||$ and $c(a,k)$ are given as in Theorem~\ref{thm: main
theorem}. 
\end{corollary}
\textbf{Proof of Corollary.}
By the proposition, we need only compute
$\ZZZ^{\PT}_{Y_{\ban}}$. Since 
\[
e(Y_{\ban}) = e(Y_{\ban}^{(\CC^{\times})^{2}}) = e(\{p,q \})=2, 
\]
by the PT/DT correspondence \cite[Theorem~1.1(a)]{Bridgeland} we have
\[
\ZZZ^{\PT}_{Y_{\ban}} = \ZZZ^{\DT}_{Y_{\ban}}\cdot M(p)^{-2}
\]
where $M(p) = \prod_{m=1}^{\infty}(1-p^{m})^{-m}$ is the MacMahon
function. The computation of $\ZZZ^{\DT}_{Y_{\ban}}$ is given by
\cite[Theorem~5.1]{BryanBanana} (the notation of \cite{BryanBanana}
uses $\hat{F}_{\ban}$ for the formal neighborhood of $F_{\infty}$ in
$Y_{\ban}$). The proof uses the topological vertex formalism of
Maulik--Nekrasov--Okounkov--Pandharipande \cite{MNOP1} to write the
partition function as a sum over vertex configurations labelled by
$(\lambda ,\mu ,\nu )$ as in Figure~\ref{fig:banana-diagram}. There is
a lengthy computation with Schur functions to reduce the sum to a
product. The resulting formula from \cite[Theorem~5.1]{BryanBanana}
can be written
\[
\ZZZ^{\DT}_{Y_{\ban}} = \prod_{\dvec >\zerovec}\prod_{k\in \ZZ}
(1-p^{k}Q^{\dvec})^{-c(||\dvec ||,k)}
\prod_{k=1}^{\infty}(1-p^{k})^{-c(0,k)} .
\] 
Then since by \cite[Cor.~2.3]{BryanBanana}, $c(0,k)=2k$ for $k>0$, the
corollary follows.\qed

\textbf{Proof of Proposition~\ref{prop: ZYinfty=ZYban}:} The
threefolds $Y_{\infty}$ and $Y_{\ban}$ are quite different. For
example, the general fiber of $Y_{\ban}\to \Delta$ is a product of
elliptic curves whereas the very general fiber of $Y_{\infty}\to
\Delta$ is a complex torus of algebraic dimension zero. Nevertheless,
the localization computation for each is the same.  Indeed, the
$(\CC^{\times})^2$-fixed subschemes are described by the same monomial
vertex ideals and matching edge partitions in the two geometries. As
in the proof of \cite[Proposition~4.9]{BryanBanana}, their Euler
characteristics and tangent-space parities are computed by the
vertex--edge \v{C}ech calculation of MNOP. For fixed partition data,
the edge contributions depend only on the normal bundles, which are
$\OO(-1)\oplus\OO(-1)$ in both cases. Thus the DT localization sums,
and hence the PT partition functions, agree.  \qed

\section{Local invariants of the bielliptic fibers}\label{sec: local invs of bielliptic fibers}

\subsection{Overview}
Recall that $F_{0}$ and $F_{1}$, the fibers of $f:Y\to \PP^{1}$ over
the points $0,1\in \PP^{1}$, are bielliptic surfaces and are multiple
fibers: scheme-theoretically $f^{-1}(0)=3F_{0}$ and
$f^{-1}(1)=4F_{1}$. Let $\Delta_{0}$ and $\Delta_{1}$ be open analytic
disks in $\PP^{1}$ about 0 and 1 respectively and let $Y_{\Delta_{i}}
= f^{-1}(\Delta_{i})$ be the corresponding tubular neighborhood of
$F_{i}$ in $Y$.

The goal of this section is to compute the local partition function
$\ZZZ^{\PT}_{Y_{i}}$ (cf. Equation~\eqref{eqn:
ZPT=ZY0*ZY1*ZYinfty}). Recall these are the generating series for the
PT invariants
\[
\int_{[\PT_{n}(Y_{\Delta_{i}},\beta_{i})]^{\vir}} 1
\]
where $\PT_{n}(Y_{\Delta_{i}},\beta_{i})  $ is the moduli space of
stable pairs $[\OO_{ Y_{\Delta_{i}}}\to \FF]$ where $\chi
(\FF)=n$, $\FF$ is set-theoretically supported on
$F_{i}$, and $[\supp (\FF)]=\beta_{i}$. 

We will begin by describing Engel's local construction of
$Y_{\Delta_{i}}$. We can do this in a geometric way that works
essentially the same for both cases so we drop the $i$ from the
notation. Throughout this section we will use 
\[
m=\begin{cases}
3&\text{for the $F_{0}$ case, and}\\
4&\text{for the $F_{1}$ case}\\
\end{cases}
\]

We will use the local construction to show that $\CC^{\times}$ acts
holomorphically on $Y_{\Delta }$ covering the identity on
$\Delta$. Over the central fiber $F$, this $\CC^{\times}$ acts
transitively on the fibers of the natural map $F\to \PP^{1}$. We use
this to show that the only nonzero PT invariants occur for $n=0$ and
$\beta=dB$ where $B$ is a primitive fiber of $F\to \PP^{1}$.

The nonzero invariants are then given by virtual localization as
\[
N_{d} = \int_{[M_{d}]^{\vir}}\frac{1}{e(N^{\vir})}
\]
where 
\[
M_{d} = \PT_{0}(Y_{\Delta},d[B])^{\CC^{\times }}
\]
and $N^{\vir}$ is its virtual normal bundle. We will show that the
$\CC^{\times}$-fixed obstruction theory on $M_{d}$ has virtual
dimension zero and that 
\[
\int_{[M_{d}]^{\vir}}\frac{1}{e(N^{\vir})} = \deg ([M_{d}]^{\vir}).
\]
Then we will compute this degree by explicitly describing $M_{d}$
and its virtual cycle. Although $M_{d}$ is not in general smooth nor
reduced, we show it is given by the (compact) zero locus of a
holomorphic vector field on a (noncompact) smooth complex
manifold. The smooth manifold is $\HilbdS^{\rho}$ where $S$ is a
certain (noncompact) elliptic surface with an order-$m$ automorphism
$\rho :S\to S$, $\HilbdS$ is the Hilbert scheme of $d$ points on $S$,
and $\HilbdS^{\rho}\subset \HilbdS$ is the locus of $\rho$-fixed
subschemes.

We will then compare the intrinsically defined
$\CC^{\times}$-invariant PT obstruction theory on $M_{d}$ to the
obstruction theory obtained from its description as the zero locus of
a vector field on $\HilbdS^{\rho}$ and use Siebert's formula to show
the associated virtual classes have the same degree.

Finally, we will use a version of the Poincar\'e--Hopf formula which
applies in our noncompact setting to show that the index of the
vector field (which is the degree of the virtual class) is given by
the topological Euler characteristic of the manifold. Consequently we
deduce that
\[
N_{d} = e(\HilbdS^{\rho})
\]
and we will use the technique of Bryan--Gyenge \cite{BryanGyenge} to
evaluate the generating series for these Euler characteristics. In
particular, we will show that
\[
\sum_{d=0}^{\infty}N_{d}q^{d} = \prod_{k=1}^{\infty}
\frac{(1-q^{mk})}{(1-q^{mk/\mu_{1}})(1-q^{mk/\mu_{2}})(1-q^{mk/\mu_{3}}) }
\]
where $(\mu_{1},\mu_{2},\mu_{3})$ are the multiplicities of the
multiple fibers of $F\to \PP^{1}$, namely
\begin{equation}\label{eqn: (mu1,mu2,m3)=(3,3,3) or (4,4,2)}
(\mu_{1},\mu_{2},\mu_{3})=\begin{cases}
(3,3,3)&\text{if $m=3$, and}\\
(4,4,2)&\text{if $m=4$.}
\end{cases}
\end{equation}

Restating this in the notation of Section~\ref{sec: enumerative
geometry of Y}, we get the main result of this section:
\begin{proposition}\label{prop: Formulas for the F0 and F1 partition functions}
The local partition functions of the bielliptic fibers
(cf. Equation~\eqref{eqn: ZPT=ZY0*ZY1*ZYinfty}) are given by
\begin{align*}
\ZZZ^{\PT}_{Y_{0}}(p,q_{0},s_{0})  &= \frac{\eta (q^{3}_{0})}{\eta (q_{0})^{3}},\\
\ZZZ^{\PT}_{Y_{1}}(p,q_{1},s_{1})&= \frac{\eta (q^{4}_{1})}{\eta
(q_{1}^{2})\eta (q_{1})^{2}}.
\end{align*}
\end{proposition}

\begin{remark}
The Gromov--Witten invariants of bielliptic surfaces have been
previously studied by Blomme \cite{BlommeBielliptic}, Oberdieck and
Williams \cite{OberdieckWilliams}, and Ab\'anades-Joglar and Eriksson
\cite{AbanadesJoglarErikssonGenusOne}. These computations are for $F$
as a \emph{surface} and thus do not directly apply to the enumerative
geometry of the \emph{local bielliptic surface }$Y_{\Delta }$ computed
here. Nevertheless, we note that the exponential of the genus-1
surface GW potential computed in the latter two works coincides with
our PT partition function.
\end{remark}

\subsection{The local description of $Y_{\Delta}$ after Engel.}
We give a self-contained geometric description of the neighborhoods
$Y_{\Delta}$ following Engel. We've extracted only the features of
Engel's construction that are required for the description of
$Y_{\Delta}$ and the computation of its PT invariants.

Let $\Delta_{t}\hookrightarrow \Mbar_{1,1}$ be an embedding of an open
analytic disk into the (coarse) moduli space of elliptic curves where
$\{t=0 \}$ maps to the point corresponding to an elliptic curve $E$
with an automorphism $\rho :E\to E$ of order $m$ (recall $m=3$ or
$m=4$). Let $\Delta_{s}\to \Delta_{t}$ be the map $t=s^{m}$ and let
\[
S\to \Delta_{s}
\]
be the corresponding elliptic surface as given by Engel
\cite[Prop~3.1(1)]{EngelS6}\footnote{Engel calls this surface $S'$,
reserving $S$ for a different, global elliptic surface which we do not
directly use.}. The surface $S$ then has an order-$m$ automorphism
$\rho :S\to S$ covering the $\ZZ_{m}$-action $s\mapsto \zeta_m s$ on $\Delta_{s}$ whose
quotient is $\Delta_{t}$. In addition to the zero section
$O:\Delta_{s}\to S$, Engel supplies a section
\[
R:\Delta_{s}\to S
\]
which is $\rho$-invariant, $R(0)=O(0)$, and translation by $R$ in the
group law is an infinite-order automorphism
\[
t_{R}:S\to S. 
\]
Engel also supplies a nontrivial line bundle $M\to S$ and
an automorphism
\[
\gamma :M^{\times}\to M^{\times }
\]
of the total space of the $\CC^{\times}$-bundle over $S$ associated to
$M$. Crucially, Engel shows that $\gamma$ is a fiberwise linear lift of the
automorphism $t_{R}\circ \rho =\rho \circ t_{R}$ and that $\gamma$ generates a free and properly
discontinuous $\ZZ $-action on $M^{\times}$ with $M^{\times}/\ZZ
=Y_{\Delta}$. The following commutative diagram summarizes the various
maps:
\begin{equation}\label{eqn: main diagram for YDelta}
\begin{tikzcd}[column sep=large, row sep=large]
M^{\times}
  \arrow[r, "p"]
  \arrow[d, "\gamma"]
&
S
  \arrow[r]
  \arrow[d, "t_{R}\circ\rho"]
&
\Delta_s
  \arrow[d, "\rho"]
\\
M^{\times}
  \arrow[r, "p"]
  \arrow[d, "{/\langle\gamma\rangle}"]
&
S
  \arrow[r]
&
\Delta_s
  \arrow[d, "{/\langle\rho\rangle}"]
\\
Y_{\Delta } \arrow[rr]
&&
\Delta_t
\end{tikzcd}
\end{equation}
The upper vertical arrows are automorphisms and the lower vertical
arrows are the corresponding quotients\footnote{Engel defines the line
bundle $M$ to be $\OO_{S}(P-O)$ where $P$ is a section satisfying
$mR=-6P$. The section $P$ is central in Engel's construction, but we
will only need $R$ and won't refer to $P$.}.

The central fiber $F\subset Y_{\Delta }$ is the bielliptic surface
which is given as follows. Let $E$ be the central fiber of $S\to
\Delta_{s}$ and let $A$ be the quotient of $M^{\times}|_{E}$ by
$\left\langle \gamma^{m} \right\rangle$. Then $A$ is an Abelian
surface with an isotrivial fibration over $E$ with fibers $\tilde{B}$
\[
0\to \tilde{B}\to A\to E\to 0.
\]
The remaining $\ZZ_{m}\cong \left\langle \gamma \right\rangle/\left\langle \gamma^{m} \right\rangle$ acts freely on $A$ by an action covering the
$\left\langle \rho \right\rangle$-action on $E$. The free quotient
$A/\ZZ_{m}$ is then $F$ and the map $A\to E$ descends to a map
\[
F\to  \PP^{1}.
\]
This fibration has general fiber $\tilde{B}$ and three multiple fibers
over the three branch points of $E\to \PP^{1}$. The multiplicities of
these fibers are $(3,3,3)$ in the $m=3$ case and $(4,4,2)$ in the
$m=4$ case. A reduced fiber of maximal multiplicity $m$ is
$B=\tilde{B}/\ZZ_{m}$, where the action is translation by an order-$m$
point.

The bielliptic surface $F$ also admits an Albanese fibration
\[
F\to \operatorname{Alb}(F)
\]
with fiber $D$. The cone of effective curve classes is generated by
$B$ and $\tfrac{1}{3}D$ (in the $m=3$ case) or $\tfrac{1}{2}D$ (in the
$m=4$ case) \cite[Lemma~1.3 and Theorem~1.4]{Serrano}. 

\subsection{Vanishing of invariants via $\CC^{\times}$-localization.}

We saw in the proof of Proposition~\ref{prop: Z(beta_i) is trivial if
p_i isa smooth fiber} that a tubular neighborhood of a general fiber
of $Y\to \PP^{1}$ admits a holomorphic $(\CC^{\times})^{2}$
action. For the bielliptic neighborhoods $Y_{\Delta}$, we still get a
holomorphic $\CC^{\times }$ action. Indeed, since $\gamma$ acts
linearly on the fibers of $M^{\times}\to S$, it commutes with the
fiberwise $\CC^{\times}$-action on $M^{\times}$. The descended action
on $Y_{\Delta}$ acts transitively on the fibers of $F\to \PP^{1}$.

In this subsection, we begin by proving the following
\begin{proposition}\label{prop: local bielliptic invs are zero unless
n=0 and beta=dB}
The PT invariants of $Y_{\Delta}$ satisfy the following vanishing
property:
\[
\deg \left([\PT_{n}(Y_{\Delta},bB+aD)]^{\vir} \right) = 0
\]
unless $n=0$ and $a=0$.
\end{proposition}
\begin{proof}
The $\CC^{\times}$-action on $Y_{\Delta}$ constructed in the previous
subsection induces a $\CC^{\times}$-action on the moduli space
$\PT_{n}(Y_{\Delta},bB+aD)$. The proposition then follows by virtual
localization \cite{GraberPandharipande}, once we establish that the
fixed-point locus $\PT_{n}(Y_{\Delta},bB+aD)^{\CC^{\times}}$ is empty
if $n\neq 0$ or if $a\neq 0$. Suppose that $[\OO \to \FF]$ is
a $\CC^{\times}$-fixed stable pair. Then $\supp (\FF)\subset
F$ must be fixed and since $\CC^{\times}$ acts transitively on the
fibers of $F\to \PP^{1}$, we see that the support must be contained in
the fibers and hence its curve class must be a multiple of $B$ and so
$a=0$. Moreover, the map $\OO \to \FF$ must be surjective
since the $0$-dimensional support of the cokernel must be fixed but the action doesn't
preserve any points. Thus $\FF=\OO_{Z}$ is the structure sheaf
of a subscheme $Z\subset Y_{\Delta}$ which is set-theoretically
supported on the fibers of $F\to \PP^{1}$ and which is fixed by
$\CC^{\times}$. We need only prove that $\chi (\OO_{Z})= 0$. To this
end we use the fact that the order-$p$ cyclic subgroup $\mu_{p}\subset
\CC^{\times}$ acts freely on $Y_{\Delta}$ for all primes. Indeed, if
$\zeta \in \mu_{p}$ and $\zeta x=\gamma^{k}x$ for a lift $x\in
M^{\times}$, then $x=\gamma^{kp}x$, and freeness of the $\left\langle
\gamma \right\rangle$-action forces $k=0$ and $\zeta =1$.  Then since
$Z$ is $\mu_{p}$-invariant, it descends to a subscheme $Z'\subset
Y_{\Delta}/\mu_{p}$. Then $\chi (\OO_{Z})=p \chi (\OO_{Z'})$ and hence
$\chi (\OO_{Z})$ is divisible by every prime and must be zero.
\end{proof}

We next show that the remaining invariants are given by the degrees
of the virtual classes on the fixed-point loci.

\begin{lemma}\label{lem: Md has trivial virtual normal bundle}
Let $M_d=\PT_0(Y_{\Delta},dB)^{\CC^{\times}}$, equipped with the
fixed part of the PT obstruction theory. Then $M_d$ has virtual
dimension zero and
$$
\deg[\PT_0(Y_{\Delta},dB)]^{\vir}=\int_{[M_{d}]^{\vir}} \frac{1}{e(N^{\vir})}=\deg[M_d]^{\vir}.
$$
\end{lemma}
\begin{proof} The first equality is the virtual localization
integration formula
\cite{GraberPandharipande}. We then compute
$[T_{Z}]-[\mathrm{Ob}_{Z}]$ as a virtual $\CC^{\times}$-character
where 
$$
T_Z=\operatorname{Ext}^1(I_Z,I_Z)_0,\qquad
\mathrm{Ob}_Z=\operatorname{Ext}^2(I_Z,I_Z)_0
$$
for a fixed stable pair corresponding to an ideal $I_Z$.

Because the $\CC^{\times}$-action is complex analytic, but not
algebraic, we cannot directly apply $\CC^{\times}$ localization in
equivariant $K$-theory (see Remark~\ref{rem: C* localization doesn't
work in cx analytic cat}). Instead, for every prime $p$, we consider
the subgroup $\mu_{p}\subset \CC^{\times}$, whose action on $Z$ is
fixed-point-free. The compact complex curve $Z$ is projective (see
\cite[Theorem~7.3]{ArtinII} and \cite[Tag~0AE7]{StacksProject}).
Since $\mu_p$ is finite, GAGA algebraizes its action on $Z$ and the
linearization of every $\mu_p$-equivariant coherent sheaf on $Z$.  We
may therefore apply the Baum--Fulton--Quart version of the
Lefschetz--Riemann--Roch \cite[Theorem~2.2]{BaumFultonQuart} which
does not require smoothness or reducedness and can be applied directly
to sheaves on the subscheme $Z$. We apply it to the
$\CC^\times$-equivariant (and hence $\mu_p$-equivariant) sheaf
\[
R\HHom (I_{Z},I_{Z})_{0}[1] \simeq \HHom (I_{Z},\OO_{Z})
\]
which is supported on $Z$. Then for nontrivial $\zeta \in \mu_{p}$,
applying \cite[Theorem~2.2~(6),(1)]{BaumFultonQuart} gives
$$
\operatorname{Tr}(\zeta\mid T_Z)
-\operatorname{Tr}(\zeta\mid\mathrm{Ob}_Z)=0.
$$
The virtual $\CC^{\times}$-character $[T_Z]-[\mathrm{Ob}_Z]$ is then a
Laurent polynomial vanishing at infinitely many roots of unity,
hence is identically zero.

Consequently, the fixed obstruction theory has virtual dimension
zero, and every moving weight has virtual rank zero. The inverse
equivariant Euler class of the virtual normal bundle therefore has
constant term $1$, with all remaining terms of positive ordinary
cohomological degree on $M_d$. These terms do not contribute against
its zero-dimensional virtual class. The second equality in the lemma
then follows.
\end{proof}

\begin{remark}\label{rem: C* localization doesn't work in cx analytic cat}
We give a short example to demonstrate that the equivariant
$K$-theoretic $\CC^{\times }$-localization theorem doesn't hold in the
complex analytic category.  As in \S\ref{subsec: vanishing}, consider
an elliptic curve $E=\CC^\times/\mu^\ZZ$ with $\abs{\mu}\neq 1$. It
carries a holomorphic action by $T\coloneqq \CC^\times$ with no fixed
points, so that $K^{T}(E^{T})=0$. Write $R(-)\coloneqq
K_0(\mathrm{Rep}_\CC^{\mathrm{fd}}(-))$. Then, by restricting a vector
bundle to a point, we obtain $K^T(E)\cong R(\mu^{\ZZ })$ as
$R(T)$-modules, where $R(T)$ acts on the right-hand side by
restriction. By $\abs{\mu}\neq 1$ and \cite[Exercise
II.6.3]{weibel-kbook} the restriction to $R(\mu^{\ZZ })$ is
injective. Hence, inverting elements in $R(T)$ leaves non-zero
elements, so that $K^{T}(E)_\mathrm{loc}\neq 0$. This contradicts the
na\"ively expected localization theorem.
\end{remark}

\subsection{The moduli space $M_{d}$ and its obstruction theory}

As in Lemma~\ref{lem: Md has trivial virtual normal bundle}, we let
\[
M_{d} = \PT_{0}(Y_{\Delta},dB)^{\CC^{\times}} 
\]
equipped with the fixed part of the PT obstruction theory. 

The moduli space $M_{d}$ is in general neither smooth nor reduced, but
we prove it is given as the zero locus of a vector field on a smooth
space.

For fixed $d$, we shrink $\Delta_s$ so that $R$ meets no
torsion points of order at most $d$ away from the central fiber.

Let $\HilbdS$ be the Hilbert scheme of $d$ points on the surface
$S$ and let
\[
\HilbdS^{\rho} \subset \HilbdS
\]
be the fixed-point locus of the induced $\rho$-action on
$\HilbdS$. $\HilbdS^{\rho}$ parameterizes length-$d$
zero-dimensional subschemes of $S$ which are invariant under
$\rho$. Both $\HilbdS$ and $\HilbdS^{\rho}$ are smooth.

\begin{proposition}\label{prop: Md is v=0 for a vector field}
There is a vector field $v\in \Gamma (T\HilbdS^{\rho})$ such that
$M_{d}$ is the scheme-theoretic zero locus of $v$. 
\end{proposition}

\begin{remark}\label{rem: for m=3 we get a global super-potential for Md}
In the case of $m=3$, $\HilbdS$ and $\HilbdS^{\rho}$ are
holomorphic symplectic manifolds and so we may identify the zero locus
of $v$ with the zero locus of the one-form $i_{v}\omega$. It turns out
that this one-form is given by $dW$ for $W:\HilbdS^{\rho}\to
\CC$, a rather explicit holomorphic function. Thus for $m=3$, $W$ is a
\emph{global superpotential} for $M_{d}$. It would be interesting to
study refined invariants and/or test the Maulik--Toda conjecture for
the local (Calabi--Yau) threefold $Y_{\Delta}$ using this
superpotential. For $m=4$, the action of $\rho $ reverses the
symplectic form on $\HilbdS$ and consequently the ambient symplectic
form restricts to zero on $\HilbdS^{\rho}$.
\end{remark}

\textbf{Proof of Proposition~\ref{prop: Md is v=0 for a vector field}:}
Let $[\OO_{Y_{\Delta}}\to \FF ]\in M_{d}$ be a $\CC^{\times}$-invariant
stable pair on $Y_{\Delta}$. In the proof of Proposition~\ref{prop: local bielliptic invs are zero unless n=0 and beta=dB}, we saw that the cokernel is trivial, so that
$\FF \cong \OO_{Z}$ for some $\CC^{\times}$-invariant subscheme
$Z\subset Y_{\Delta}$. Let $\tilde{Z}\subset M^{\times}$ be the
$\CC^{\times}$-invariant subscheme pulled back from $Z$. Then since
$\tilde{Z}$ is $\CC^{\times}$-invariant and its corresponding 1-cycle
is a collection of $d$ fibers of $M^{\times}\to S$, $\tilde{Z}$ must
be the pullback of a length-$d$ zero-dimensional subscheme $P\subset
S$. Thus, we see that 
\[
M_{d}\subset \HilbdS.
\]
Conversely, a subscheme $P\subset S$ pulls back to a $\gamma$-invariant
subscheme $\tilde{Z}\subset M^{\times}$ (and hence
corresponds to a point $[Z]\in M_{d}$) if and only if $P$ is invariant
under $\rho \circ t_{R}$ (cf. the diagram in Equation~\eqref{eqn: main diagram for
YDelta}). This gives us a scheme-theoretic isomorphism
\[
M_{d}\cong \HilbdS^{\rho \circ t_{R}}. 
\]

On every finite infinitesimal neighborhood of $E$, translation
by $R$ is unipotent. Consequently, invariance under $t_R^m$
implies invariance under $t_R$, by taking the unipotent
$m$th root. Since $(\rho\circ t_R)^m=t_R^m$, invariance under
$\rho\circ t_R$ is therefore equivalent to simultaneous
$\rho$- and $t_R$-invariance. This argument applies to
families over local Artinian $\CC$-algebras and hence gives us the following scheme-theoretic isomorphism
\[
\HilbdS^{\rho \circ t_{R}}\cong \left(\HilbdS^{\rho} \right)^{t_{R}}. 
\]

The $\ZZ$-action on $S$ generated by $t_{R}$ sits inside the $(\CC
,+)$-action on $S$ given by $t_{\epsilon R}$, translation by the
section $\epsilon R$ for all $\epsilon \in \CC$.\footnote{Using the
cover $\CC\times\Delta_s\to S$, lift $R$ to a section $(r(s),s)$ with
$r(0)=0$. The translations $(z,s)\mapsto(z+\epsilon r(s),s)$ commute
with the period translations and therefore descend to a $(\CC,+)$-action
on $S$, whose time-one map is $t_R$.} This induces a $(\CC ,+)$-action
on $\HilbdS$ which commutes with $\rho$ and hence acts on
$\HilbdS^{\rho}$. Every Artin family in the $t_R$-fixed locus is
contained in a finite infinitesimal neighborhood of $E$. On such a
neighborhood the action is polynomial in $\epsilon$, since its
infinitesimal generator is nilpotent. Zariski density of $\ZZ$ in
$\CC$ therefore gives the following scheme-theoretic isomorphism.

\[
\left(\HilbdS^{\rho} \right)^{t_{R}} \cong
\left(\HilbdS^{\rho} \right)^{(\CC ,+)}.
\]
Then let $v_{d}$ be the vector field generated by the $(\CC ,+)$-action on
$\HilbdS^{\rho}$. We thus obtain our isomorphism
\[
M_{d}\cong \left(\HilbdS^{\rho} \right)^{(\CC ,+)}\cong \{v_{d}=0 \}.
\]
\qed

\bigskip

Next we explicitly identify the $\CC^{\times}$-fixed PT obstruction
theory on $M_{d}$. Let 
\[
V_{d}\to M_{d}
\]
be $T\HilbdS |_{M_{d}}$, the tangent bundle of
$\HilbdS$ restricted to $M_{d}\subset \HilbdS$. Since
$M_{d}$ is the fixed locus of the automorphism $t_{R}\circ \rho
:\HilbdS\to \HilbdS$, $d(t_{R}\circ \rho )$ acts as a bundle
automorphism of $V_{d}$ which we denote by
\[
\phi \coloneqq d(t_{R}\circ \rho ):V_{d}\to V_{d}.
\]

\begin{proposition}\label{prop: TPT = [Vd-->Vd]}
Let $\TT_{\PT}=R\pi_{*}R\HHom (\I ,\I )_{0}[1]$ be the PT virtual
tangent complex on $M_{d}$ and let $\TT^{\CC^{\times}}_{\PT}$ be its
$\CC^{\times}$-invariant part. Then
\[
\TT^{\CC^{\times}}_{\PT} = [V_{d}\xrightarrow{\phi -1}V_{d}]. 
\]
\end{proposition}
\begin{proof}
Since all the PT pairs in $M_{d}$ are of the form
$[\OO_{Y_{\Delta}}\to \OO_{Z}]$ we may replace the universal stable
pair by the universal ideal sheaf: $\I \subset \OO_{Y_{\Delta}\times
M_{d}}$. We define $\DD (-)$ by
\[
\DD (\FF ) = R\HHom (\FF ,\FF )_{0}[1].
\]
By definition \cite[\S~2.3, (2.12)--(2.13)]{Pandharipande-Thomas}, the PT virtual tangent
complex of $M_{d}$ is $\TT_{\PT}=R\pi^{Y}_{*}\DD (\I )$ where 
\[
\pi^{Y}:Y_{\Delta }\times M_{d}\to M_{d}.
\]
The native $\CC^{\times}$-invariant PT obstruction theory on $M_{d}$ is then
supplied by taking the $\CC^{\times}$-invariant part of $\TT_{\PT}$,
dualizing, and using the universal Atiyah class 
\[
\eta :(\TT_{\PT}^{\CC^{\times }})^{\vee}\to
L^{\bullet}_{M_{d}}.
\]

As we have previously seen, the moduli space $M_{d}$ parameterizes 3
equivalent moduli problems:
\begin{enumerate}
\item $\CC^{\times}$-invariant subschemes on $Y_{\Delta}$,
\item $\CC^{\times}$- and $\gamma$-invariant subschemes on
$M^{\times}$, and
\item $t_{R}\circ \rho$-invariant subschemes on $S$.
\end{enumerate}
Let
\[
\I \subset \OO_{Y_{\Delta}\times M_{d}},\quad \tilde{\I } \subset
\OO_{M^{\times }\times M_{d}},\quad \J \subset \OO_{S\times
M_{d}} 
\]
be the corresponding universal ideal sheaves and consider the
following diagram:
\[
\begin{tikzcd}[column sep=large, row sep=large]
Y_{\Delta } \times M_d \arrow[dr, "\pi^{Y}"']
&
M^{\times} \times M_d
  \arrow[l, "q"']
  \arrow[r, "p"]
  \arrow[d, "\pi^{M^{\times}}"]
&
S \times M_d \arrow[dl, "\pi^{S}"]
\\
& M_d &
\end{tikzcd}
\] 
The universal sheaves are related by the pullback maps
\[
q^{*}(\I )=\tilde{\I}=p^{*}(\J )
\]
which then induce equivalences
\[
q^{*}(\DD (\I) )\cong \DD (\tilde{\I})\cong p^{*}(\DD (\J )).
\]

For the ideal sheaf $\J =\J_{P}$ we have $\DD (\J_{P})=\HHom
(\J_{P},\OO_{P})$, a complex supported in degree zero given by a sheaf
supported on $P$. Since $P\subset S\times M_{d}$ is dimension zero
over $M_{d}$, we see that $R\pi^{S}_{*}\DD (\J )$ has no higher
cohomology and is given by the vector bundle $V_{d}\to M_{d}$. 
Indeed, the universal
ideal sheaf $\J$ on $S\times M_{d}$ is the restriction of the
universal ideal sheaf on $S\times \HilbdS$ where the obstruction sheaf
vanishes and the tangent sheaf is $T\HilbdS$.

Now  we consider $R\pi^{M^{\times}}_{*}\DD (\tilde{\I})$. The complex
$\DD (\tilde{\I})$ is also a sheaf supported in degree zero and
moreover the support of this sheaf is $\tilde{Z}\subset
M^{\times}\times M_{d}$, the universal subscheme. Then since
$\tilde{Z}$ is affine over $M_{d}$, we see that
\[
W_{d}=R\pi^{M^{\times}}_{*}\DD (\tilde{\I})
\]
is also concentrated in degree zero. In this case it  is an infinite-rank
vector bundle $W_{d}\to M_{d}$. This bundle comes with both a $\gamma$-
and a $\CC^{\times}$-action induced by the corresponding actions on
$M^{\times}$. Deformations of an ideal on $M^{\times}$ which come from
deformations of an ideal on $S$ are precisely the $\CC^{\times}$-invariant
deformations so we see that 
\[
V_{d}\cong W_{d}^{\CC^{\times}}.
\]
The deformations of an ideal on $M^{\times}$ which come from a
deformation of a $\CC^{\times}$-invariant ideal on $Y_{\Delta}$ are
those deformations which are both $\CC^{\times}$- and $\gamma$-invariant.
Since $\gamma$ covers $t_{R}\circ \rho$, the induced
$\gamma$-action on $W_{d}^{\CC^{\times}}=V_{d}$ is given by
$d(t_{R}\circ \rho )=\phi$. Since $q$ is a covering with deck group
$\ZZ$ and the higher pushforwards upstairs vanish,
$R\pi^{Y}_{*}\DD(\I)$ is computed by the group cochain complex of
$\ZZ$ acting on $W_d$ \cite[\S5.3, Corollary~3]{GrothendieckTohoku}.
Taking $\CC^{\times}$-invariants therefore identifies
$\TT^{\CC^{\times}}_{\PT}$ with the derived $\ZZ$-invariant part of
$[V_d]$, where a generator acts by $\phi$.

To compute the derived $\phi$-invariant part of the bundle $V_{d}\to
M_{d}$, regarded as a complex concentrated in degree 0, we regard
$V_{d}$ as an $A=\CC [u,u^{-1}]$-module where $u^{k}$ acts by
$\phi^{k}$. Then the trivial $A$-module $\CC$ has a free resolution
\[
A\xrightarrow{u-1} A
\]
and so the derived $\phi$-invariant part of $V_{d}$ is given by
\[
R\Hom_{A}([A\xrightarrow{u-1} A],V_{d}) = [V_{d}\xrightarrow{\phi
-1}V_{d}]
\]
and we get our isomorphism
\[
\TT^{\CC^{\times}}_{\PT} = [V_{d}\xrightarrow{\phi -1}V_{d}].
\]   
\end{proof}

\subsection{Comparison of virtual obstruction theories, Siebert's
formula, and noncompact Poincar\'e--Hopf.} 

In the previous subsection, we identified the $\CC^{\times}$-invariant PT
tangent--obstruction complex on $M_{d}$ as 
\[
[V_{d}\xrightarrow{\phi -1}V_{d}].
\]
Since we have also explicitly exhibited $M_{d}$ as the zero locus of a
section of a vector bundle on a smooth space, namely $M_{d}\cong \{v_{d}=0
\}$ for $v_{d}\in \Gamma (T\HilbdS^{\rho})$, it has a natural
obstruction theory with tangent--obstruction complex given by
\[
[T_{d}\xrightarrow{dv_{d}}T_{d}]
\]
where $T_{d}=T\HilbdS^{\rho}|_{M_{d}}$.

The two tangent--obstruction theories $[V_{d}\xrightarrow{\phi
-1}V_{d}]$ and $[T_{d}\xrightarrow{dv_{d}}T_{d}]$ on $M_{d}$ are a
priori different; however, the degrees of the associated dimension-zero
virtual classes are the same. Indeed, by Siebert's formula
\cite[Theorem~4.6 and Remark~4.7(1)]{Siebert} 
\[
[M_{d}]^{\vir} = \left\{c([\TT ])^{-1}\cap c_{F}(M_{d}) \right\}_{0}
\]
where $c_{F}$ is Fulton's intrinsic canonical class and $c([\TT
])^{-1}$ is the inverse of the total Chern class of the $K$-theory
class of the tangent--obstruction complex. Since in our case, both
tangent--obstruction theories have a trivial $K$-theory class, the
corresponding degrees of the virtual classes are the same. In
particular 

\begin{equation*}
  N_{d}=\deg \{c_{F}(M_{d}) \}_{0}=\deg\left\{c(T\HilbdS^{\rho }
|_{M_d})\cap s(M_d,\HilbdS^{\rho })\right\}_0
\end{equation*}
where $s(M_d,\HilbdS^{\rho })$ is the Segre class of the zero scheme
\cite[Proposition~6.1(a) and Example~4.2.6(a)]{Fulton}. Now we use the description of $M_{d}=\{v_{d}=0 \}$ as the
scheme-theoretic zero locus of the vector field $v_{d}$ to compute the above invariant as the index of $v_d$. 

Here, the index of a vector field whose zero locus has compact support is
defined as follows.  Choose a compact manifold with boundary
$H_d\subset \HilbdS^{\rho}$ such that $M_d$ is contained in its
interior. We define $\ind(v_d)$ to be the sum of the ordinary
Poincar\'e--Hopf indices of a smooth transverse perturbation of $v_d$
which agrees with $v_d$ near $\partial H_d$. This is independent of
the perturbation and the isolating neighborhood \cite[Theorem~1.1.2
and Definition~1.1.3]{BSS}.

This index is the degree of the localized top Chern class
of $T\HilbdS^{\rho }$ determined by $v_d$
\cite[\S\S1.6.3 and 1.6.7(a)]{BSS}. Fulton's formula for
this class therefore gives
$$
\deg\left\{
c(T\HilbdS^{\rho } |_{M_d})\cap s(M_d,\HilbdS^{\rho })
\right\}_0
=
\ind(v_d).
$$
The compatibility with the topological localized class is
given by \cite[Theorem~19.2 and Example~19.2.6]{Fulton}.

We have a convenient choice for the compact manifold with boundary $H_{d}$
constructed as follows. Let 
\[
\pi_{d}:\HilbdS^{\rho} \to \Sym^{d}(\Delta_{s})
\]
be the proper map induced by the support map. Since $M_{d}$ is
set-theoretically supported on $\pi_{d}^{-1}(0)$, we may take
\[
H_{d} = \pi_{d}^{-1}(\overline{B}_{\epsilon}(0))
\]
where  
\[
\overline{B}_{\epsilon}(0)\subset \Sym^{d}(\Delta_{s})\subset \Sym^{d}(\CC )\subset \CC^{d}
\]
is a closed ball of radius $\epsilon$ about the origin.

Note that all $\epsilon >0$ are regular values for the function
$||\pi_{d}||: \HilbdS^{\rho}\to \RR$ and consequently, $H_{d}$ is a
smooth manifold with boundary. We also note that the vector field
$v_{d}$ is tangent to the fibers of $\pi_{d}$ since the vector field
$v_{d}$ is generated by translations in the fibers of $S\to
\Delta_{s}$.  We may now apply the following elementary version of
Poincar\'e--Hopf for a manifold with boundary.

\begin{lemma}\label{lem: poincare-hopf for manifold with boundary} Let
$H$ be a compact oriented smooth manifold with boundary and let $v$ be
a vector field which is parallel to the boundary and nonzero on the
boundary. Then the index of $v$ is the topological Euler
characteristic of $H$:
\[
\ind (v) = e(H).
\]
\end{lemma}
\begin{proof}
Let $DH=H\cup_{\partial H}\overline{H}$ be the double of $H$: the
oriented manifold obtained by gluing two copies of $H$ (with opposite
orientations) to each other along the boundary. Since $v$ is tangent
to the boundary, it extends to a vector field $Dv$ on $DH$. Then
applying the ordinary Poincar\'e--Hopf formula to $DH$, we get 
\[
2\ind (v) = \ind (Dv) = e(DH) = 2e(H)
\]
where the last equality follows from $e(\partial H)=0$ (which follows
from Poincar\'e--Hopf on $\partial H$). 
\end{proof}

Finally, we note that $e(\HilbdS^{\rho})=e(H_{d})$ because they are
both equal to $e(\pi_{d}^{-1}(0))$ since the fibers of $\pi_{d}$ over
nonzero points admit fixed-point-free torus actions and hence, as in
the proof of Proposition~\ref{prop: Z(beta_i) is trivial if p_i isa
smooth fiber}, have Euler characteristic zero. Applying this and the
lemma we get
\[
N_{d} = \ind (v_{d}) = e(\HilbdS^{\rho}).
\]

\subsection{The computation of the
generating series via the method of Bryan--Gyenge.}

We now compute the generating series
\[
\sum_{d=0}^{\infty} N_{d}q^{d} = \sum_{d=0}^{\infty}
e(\HilbdS^{\rho})q^{d}. 
\]

A very closely related problem was considered by Bryan and Gyenge \cite{BryanGyenge}. They
computed the series
\[
\sum_{d=0}^{\infty}e\left(\Hilb^{d}(X)^{G} \right) q^{d}
\]
where $X$ is a $K3$ surface and $G$ is an action of a finite group
acting symplectically. Their method applies to our situation and in
particular we may apply \cite[Equation~2.1]{BryanGyenge} to our
situation. To that end, let $S^{\circ}\subset S$ be the locus where
$\ZZ_{m}$ acts freely. The nonfree locus consists of three
$\ZZ_{m}$-orbits whose stabilizers have orders
$(\mu_{1},\mu_{2},\mu_{3})$ given by Equation~\eqref{eqn:
(mu1,mu2,m3)=(3,3,3) or (4,4,2)}. Then
\cite[Equation~2.1]{BryanGyenge} gives
\[
\sum_{d=0}^{\infty}e\left(\HilbdS^{\rho} \right)q^{d} =
\left(\sum_{d=0}^{\infty}e\left(\Hilb^{d}(S^{\circ} /\ZZ_{m})
\right)q^{md} \right)\cdot \prod_{i=1}^{3} \left(\sum_{d=0}^{\infty}
e\left(\Hilb^{d}_{0}(\CC^{2})^{\ZZ_{\mu_{i}}}
\right)q^{\tfrac{md}{\mu_{i}}} \right). 
\]

Let
\[
P(q) = \prod_{n=1}^{\infty}(1-q^{n})^{-1}.
\]
Then the classical formula of G\"ottsche \cite[Theorem~0.1,
equation~(2)]{Gottsche} along with the second formula\footnote{This
formula in \cite{BryanGyenge} holds for our $\ZZ_{4}$-action on
$\CC^{2}$ even though it does not act symplectically---the argument
only uses that the action commutes with the action of the torus.} in
\S~3.1 of \cite{BryanGyenge} gives
\[
\sum_{d=0}^{\infty}e\left(\HilbdS^{\rho} \right)q^{d}
=P(q^{m})^{e(S^{\circ}/\ZZ_{m})}\prod_{i=1}^{3}P(q^{m/\mu_{i}}).  
\]

Then since
\begin{align*}
e(S^{\circ}/\ZZ_{m}) &=
\frac{1}{m}\left(e(S)-\sum_{i=1}^{3}\frac{m}{\mu_{i}} \right)\\
&= -\left(\frac{1}{\mu_{1}}+\frac{1}{\mu_{2}}+\frac{1}{\mu_{3}}
\right)\\
&=-1
\end{align*}
we get
\[
\sum_{d=0}^{\infty}e\left(\HilbdS^{\rho} \right)q^{d} =
\frac{\prod_{i=1}^{3}P(q^{m/\mu_{i}})}{P(q^{m})} = \frac{\eta
(q^{m})}{\prod_{i=1}^{3}\eta (q^{m/\mu_{i}})}. 
\]

Thus we have proven
\[ 
\sum_{d=0}^{\infty} N_{d} q^{d} =
\left\{
\begin{aligned}
  \dfrac{\eta(q^3)}{\eta(q)^3} \quad 
    &\quad \text{ if $m=3$, and} \\[8pt]
  \dfrac{\eta(q^4)}{\eta(q)^2\eta(q^2)}
    &\quad  \text{ if $m=4$.}
\end{aligned}
\right.
\]
which completes the proof of Proposition~\ref{prop: Formulas for the F0
and F1 partition functions}.

\section{Putting it all together.}

Combining Corollary~\ref{cor: formula for ZYinfty}
and Proposition~\ref{prop: Formulas for the F0 and F1 partition
functions} with Equation~\eqref{eqn: ZPT=ZY0*ZY1*ZYinfty}, we
get
\[
\ZZZ^{\PT}_{Y} =  \frac{\eta (q^{3}_{0})}{\eta (q_{0})^{3}}\cdot \frac{\eta
(q^{4}_{1})}{\eta (q_{1}^{2})\eta (q_{1})^{2}}\cdot 
\prod_{\dvec >\zerovec}\prod_{k\in \ZZ }
\left(1-p^{k}Q^{\dvec }
\right)^{-c(||\dvec ||,k)} . 
\]

Then by applying Pardon's PT/GW correspondence, we finish the proof of
Theorem~\ref{thm: main theorem}. 

\bibliographystyle{amsplain}
\bibliography{localbib}

\end{document}